\documentclass[11pt]{amsart}
\usepackage{amssymb}
\usepackage[backend=biber,style=alphabetic]{biblatex}

\newtheorem{theorem}{Theorem}
\newtheorem{lemma}[theorem]{Lemma}
\DeclareMathOperator{\rank}{rank}
\DeclareMathOperator{\supp}{supp}
\DeclareMathOperator{\Tor}{Tor}
\newcommand{\R}{\mathbb R}
\newcommand{\E}{\mathcal E}

\begin{document}

\title{Nonflatness of the planar coordinate projection}
\author{Qingyun Zeng}
\address{Department of Mathematics,
  University of Pennsylvania, Philadelphia, PA 19104}
\email{qze@math.upenn.edu}
\date{November 30, 2026}

\begin{abstract}
The coordinate projection \(\R^3\to\R^2\) induces a nonflat map of
ordinary rings of smooth functions. We exhibit a two-generated ideal
whose inclusion in the base ring ceases to be injective after
extension of scalars. No principal ideal has this property for the
global map. The same construction proves nonflatness for smooth
germs at the origin and for the extension obtained by shrinking the
base neighborhood while keeping the entire real fiber.
\end{abstract}

\maketitle

\section{Introduction}

Does every Euclidean coordinate projection induce a flat map of
ordinary rings of smooth functions? In 2023 Steffens listed this
flatness assertion among several equivalent conditions and recorded it
as open \cite[Proposition~4.0.2(2)(a), pp.~153--154]{Steffens2023}.
We give a negative answer for a planar base and one fiber variable.

The construction also applies to two germ versions of the
projection. Let \(\E_d\) denote the ring of germs at \(0\) of real
smooth functions on \(\R^d\), and put
\[
 S_{\R}=\varinjlim_{V\ni0} C^\infty(V\times\R),
\]
where \(V\) ranges over open neighborhoods of \(0\) in \(\R^2\)
and the transition maps are restrictions in the base variable.

\begin{theorem}\label{thm:nonflat}
For each coordinate pullback \(A\to B\) in the list
\[
 C^\infty(\R^2)\longrightarrow C^\infty(\R^3),\qquad
 \E_2\longrightarrow\E_3,\qquad
 \E_2\longrightarrow S_{\R},
\]
there is a two-generated ideal \(I\subset A\) for which the
multiplication map \(I\otimes_A B\to B\) has nonzero kernel.
In particular, \(B\) is not flat over \(A\). All tensor products
are ordinary algebraic tensor products.
\end{theorem}

For the global map the generator count is sharp. For \(n,r\geq1\)
and every principal ideal \(J\subset C^\infty(\R^n)\), multiplication
\(J\otimes_{C^\infty(\R^n)}C^\infty(\R^{n+r})
\to C^\infty(\R^{n+r})\) is injective. This is the case of
\cite[Lemma~4.0.27(1), pp.~161--162]{Steffens2023} where the closed
subset of the fiber is all of \(\R^r\): the ideal of functions flat
on the whole product is then zero.

Write the two generators as a row \(a\). A syzygy of \(a\) is a
column \(c\) satisfying \(ac=0\). We construct local rows with
finite families of syzygies that require arbitrarily many columns
to generate, even when the generating columns can be any smooth
syzygies of the row. Rescaling these rows into disjoint balls that
accumulate at the origin gives one row on the plane.

A single smooth relation on \(\R^2\times\R\) takes the prescribed
syzygies as its values at fiber coordinates tending to \(0\).
If its tensor class were zero, one finite list of base syzygies
would express all sufficiently late samples on a common neighborhood
of the origin. Every such neighborhood contains a ball on which
that list is too short.

The proof is independent of the higher-dimensional construction
in \cite{ZengNonflatness2026}. The four-generated Euclidean ideal
in that construction is also closed and satisfies compactwise
{\L}ojasiewicz inequalities. We do not need either property for
the two-generated ideal here.

\section{A local lower bound for syzygy columns}

\begin{lemma}\label{lem:local}
For each \(m\geq1\) there is a smooth two-entry row \(a^{(m)}\)
on \(\R^2\) with smooth column syzygies \(h_0,\ldots,h_m\) having
the following property. On any neighborhood of \(0\), if the
second coordinates of the \(h_q\) are smooth linear combinations of
the second coordinates of \(N\) syzygies of \(a^{(m)}\), then
\(N\geq m+1\).
\end{lemma}

\begin{proof}
For a closed set \(K\subset\R\), write \(K^{(0)}=K\) and let
\(K^{(q+1)}\) be the set of accumulation points of \(K^{(q)}\).
Define compact countable sets by
\[
 K_0=\{0\},\qquad
 K_{\ell+1}=\{0\}\cup\bigcup_{j\geq1}
     \bigl(2^{-j}+2^{-j-2}K_\ell\bigr).
\]
The copies of \(K_\ell\subset[0,1]\) lie in the disjoint closed
intervals \(2^{-j}+2^{-j-2}[0,1]\), which accumulate only at \(0\).
Adjoining \(0\) to the union of the compact copies therefore makes
\(K_{\ell+1}\) compact. Away from \(0\), derived sets can be computed
separately in each copy. As long as the copies
of \(K_\ell^{(q)}\) are nonempty, they accumulate at \(0\); once they
disappear, the remaining singleton \(\{0\}\) has empty derived set.
Induction gives
\(K_\ell^{(\ell)}=\{0\}\) and \(K_\ell^{(\ell+1)}=\varnothing\).
It also gives density of \(K_\ell^{(q)}\setminus K_\ell^{(q+1)}\)
in \(K_\ell^{(q)}\): away from \(0\) use the density in the
corresponding copy, and at \(0\) use the nonempty layers in
arbitrarily late copies when \(q<\ell\), or the final singleton
\(\{0\}\) when \(q=\ell\).

Fix \(K=K_m/64\), and put \(S_q=K^{(q)}\setminus K^{(q+1)}\)
for \(0\leq q\leq m\). In any open interval \(J\ni0\),
the set \(S_q\cap J\) is nonempty and dense in \(K^{(q)}\cap J\).
For \(1\leq k\leq m\), we now choose mutually disjoint open
sets \(D_k\subset\R\setminus K\) satisfying
\begin{equation}\label{eq:closure}
 \overline{D_k}\cap K=K^{(k)}.
\end{equation}
For each \(k\), choose a sequence \(p_{k,j}\in K^{(k)}\) with dense
tails, for instance by repeating successively longer prefixes of a
dense list. For each \(j\) in turn, and then for each \(k\), choose
an open interval \(I_{k,j}\) whose closure lies within \(2^{-j}\)
of \(p_{k,j}\) and is disjoint from \(K\) and all earlier interval
closures. This is possible because the finitely many earlier
closures miss \(p_{k,j}\) and \(K\) has empty interior.
Set \(D_k=\bigcup_j I_{k,j}\). Density of the tails and the bound
\(2^{-j}\) give \(K^{(k)}\subset\overline{D_k}\). Conversely,
each point of \(\overline{D_k}\cap K\) is approached by points of
\(I_{k,j}\) with \(j\to\infty\), since no individual closure meets
\(K\). Their distances to the closed set \(K^{(k)}\) tend to zero.
This proves \eqref{eq:closure}.

For any open subset of \(\R\), there is a nonnegative smooth function
on \(\R\) that is positive exactly on that set and flat on its
complement. Indeed, cover the open set by interiors of countably many
closed intervals contained in it and take a bump positive on each
interior and zero outside that interval. Weight the \(j\)-th bump
by a positive constant so that all derivatives
through order \(j\) have sup norm at most \(2^{-j}\).
The series converges uniformly in each derivative order, and all
derivatives vanish term by term on the complement.

Choose \(\delta_k\) positive precisely on \(D_k\) in this way.
For \(q<m\), choose \(\gamma_q\) positive precisely outside
\(\overline{\bigcup_{k>q}D_k}\), and let \(\gamma_m=1\).
Then \(\gamma_q\delta_k=0\) for \(k>q\), and \(\gamma_q>0\) on
\(S_q\) because, by \eqref{eq:closure}, the closure of
\(\bigcup_{k>q}D_k\) meets \(K\) only in \(K^{(q+1)}\).
In coordinates \((t,z)\) set
\[
 P_m(t,z)=\sum_{k=1}^m t^{m-k}\delta_k(z),\qquad
 a^{(m)}=(-t^m,P_m).
\]
The columns \(h_q=(u_q,v_q)^{\mathsf T}\), defined by
\[
 v_q=t^q\gamma_q,\qquad
 u_q=\gamma_q\sum_{k=1}^q t^{q-k}\delta_k,
 \qquad 0\leq q\leq m,
\]
are syzygies: the terms with \(k\leq q\) cancel in
\(-t^m u_q+P_m v_q\), and those with \(k>q\) vanish by the
choice of \(\gamma_q\).

Consider any syzygy \((u,v)^{\mathsf T}\) on a product neighborhood
of \(0\). On each slice \(z\in D_k\) in this product, only the term
\(t^{m-k}\delta_k(z)\) contributes to \(P_m\). Cancelling for
\(t\ne0\) and extending by continuity to \(t=0\) gives
\(\delta_k(z)v=t^ku\). Since \(\delta_k(z)>0\), we have
\(\partial_t^i v(0,z)=0\) for \(i<k\). Continuity in \(z\) and
\eqref{eq:closure} extend this vanishing to \(K^{(k)}\) in the product.

Suppose the second coordinates of \(N\) arbitrary syzygies of
\(a^{(m)}\) form a row \(C_2\) with
\[
 (v_0,\ldots,v_m)=C_2 L
\]
for a smooth \(N\times(m+1)\) coefficient matrix \(L\) on a common
product with \(z\)-interval \(J\ni0\). Number the columns of \(L\)
from \(0\) to \(m\) and let \(L_q(z)\)
consist of the columns \(q,\ldots,m\) of \(L(0,z)\).
For \(z\in S_q\cap J\), every entry of \(C_2\) has zero
normal derivatives below order \(q\): for \(q>0\) apply the preceding
argument with \(k=q\); for \(q=0\) the condition is empty.
Taking the \(q\)-th normal derivative at \((0,z)\) in columns
\(q,\ldots,m\) of the identity above gives
\[
 \frac{1}{q!}\partial_t^q C_2(0,z)\, L_q(z)
     =\gamma_q(z)(1,0,\ldots,0).
\]
Here \(v_{q+1},\ldots,v_m\) contribute zero, being multiples of
\(t^{q+1}\). By the Leibniz rule, every term in which \(L\) is
differentiated contains a derivative of \(C_2\) of order below \(q\),
so it vanishes. Since \(\gamma_q>0\) on \(S_q\), the identity puts
the first coordinate line in the row space of \(L_q(z)\). For \(q<m\),
deleting that coordinate maps this row space onto the row space of
\(L_{q+1}\), with kernel exactly that line. Consequently,
\(\rank L_{q+1}=\rank L_q-1\) on \(S_q\cap J\) for \(q<m\).

Suppose \(N\leq m\). Initially \(\rank L_0\leq N\) on \(K\cap J\).
For \(q<N\), a bound \(\rank L_q\leq N-q\) on \(K^{(q)}\cap J\)
implies \(\rank L_{q+1}\leq N-q-1\) on \(S_q\cap J\).
It is this upper bound that passes to the next layer: the minors of
order \(N-q\) vanish on \(S_q\cap J\), hence by density throughout
\(K^{(q)}\cap J\), which contains \(K^{(q+1)}\cap J\). After
\(N\) steps the rank of \(L_N\) is zero on \(K^{(N)}\cap J\),
contradicting the displayed derivative identity for \(q=N\), whose
right-hand side is nonzero on the nonempty set \(S_N\cap J\).
For \(N=0\) the same contradiction occurs immediately on \(S_0\cap J\).
Since every neighborhood of \(0\) contains a product as above,
this proves the lemma.
\end{proof}

\section{One row with no finite common frame}

For \(n\geq1\), put \(X_n=(2^{-n},0)\), \(r_n=2^{-2n-5}\),
and \(Y_n(X)=(X-X_n)/r_n\). The closed balls of radius \(r_n\)
about \(X_n\) are disjoint, and every neighborhood of \(0\)
contains all sufficiently late balls.
Write \(a^{(n)}\) and \(h_0^{(n)},\ldots,h_n^{(n)}\) for the row
and tuple of Lemma~\ref{lem:local} with \(m=n\).
Choose smooth cutoffs \(\chi,\psi\) on \(\R^2\), supported in
the unit ball, both equal to \(1\) near \(0\), with \(\chi=1\)
on a neighborhood of \(\supp\psi\). Define the rescaled row and
columns on \(\R^2\) by
\[
 A_n=\chi(Y_n)a^{(n)}(Y_n),\qquad
 G_{n,q}=\psi(Y_n)h_q^{(n)}(Y_n)\quad(0\leq q\leq n).
\]
Since these rescaled functions are compactly supported, we can
choose weights \(w_n>0\) such that
\[
  w_n\Bigl(\|A_n\|_{C^n}+\sum_{q=0}^n\|G_{n,q}\|_{C^n}\Bigr)
  \leq 2^{-n^2},
\]
using sup norms over \(\R^2\) of all derivatives of order at
most \(n\). Set
\[
 a=\sum_{n\geq1}w_n A_n,\qquad f_{n,q}=w_nG_{n,q}.
\]
The series defining \(a\) converges uniformly in every derivative
order, so \(a\) is smooth. Disjoint supports and the equations
\(a^{(n)}h_q^{(n)}=0\) give \(a f_{n,q}=0\) for all \(n,q\).
Enumerate these columns as \(f_j\), \(j\geq1\), by increasing
\(n\) and then increasing \(q\). The enumerated family decays
rapidly: for every \(s,M\) the quantities
\((j+1)^M\|f_j\|_{C^s}\) are bounded in \(j\), since the indices
in block \(n\) are \(O(n^2)\) and
\(\|f_{n,q}\|_{C^s}\leq2^{-n^2}\) for \(n\geq s\).

On no neighborhood \(V\) of \(0\) does the family \((f_j)_{j\geq1}\)
lie in the span of a finite list of smooth syzygies of \(a\).
In such a presentation the coefficients in \(C^\infty(V)\) could
depend on \(j\), but the list and the neighborhood would be fixed.

Indeed, given a proposed list of length \(N\) on \(V\), choose
\(n\) with \(n+1>N\) so late that the \(n\)-th ball lies in \(V\).
Near \(X_n\) both cutoffs are \(1\), so \(a=w_na^{(n)}(Y_n)\)
and \(f_{n,q}=w_nh_q^{(n)}(Y_n)\). Pull the proposed presentation
back by \(Y_n^{-1}\). Since \(w_n>0\), the listed columns now
annihilate \(a^{(n)}\) near \(0\). Dividing the coefficients by
\(w_n\) would express all \(n+1\) columns \(h_q^{(n)}\) through
these \(N\) syzygies. Even for the second coordinates alone,
Lemma~\ref{lem:local} rules this out.

\section{The ordinary tensor obstruction}

Take \(\varphi\in C_c^\infty((-1,1))\) with \(\varphi(0)=1\) and
set \(y_j=(j+1)^{-1}\), \(s_j=[100(j+1)^2]^{-1}\). The intervals
\((y_j-s_j,y_j+s_j)\) are disjoint. Define a column \(b\) on
\(\R^2\times\R\) by
\[
 b(X,y)=\sum_{j\geq1}\varphi\bigl((y-y_j)/s_j\bigr)f_j(X)
 \quad(y\ne0),\qquad b(X,0)=0.
\]
Away from \(y=0\) the sum is locally finite. On the support of
the \(j\)-th term, differentiating the bump \(\beta\) times in \(y\)
introduces a factor bounded by a constant times \((j+1)^{2\beta}\),
and \(|y|\) is comparable to \((j+1)^{-1}\). By the rapid decay
of the \(f_j\), every mixed derivative of \(b\) is \(O(|y|^M)\)
as \(y\to0\) for every \(M\), uniformly on compact base sets.
Extend these derivatives by zero at \(y=0\). There the difference
quotients in \(y\) tend to zero by the same estimate, and the base
derivatives vanish since each extension is zero on that slice.
Induction on derivative order now gives smoothness of \(b\).
By construction,
\begin{equation}\label{eq:samples}
 a_1 b_1+a_2 b_2=0,\qquad b(X,y_j)=f_j(X).
\end{equation}

\begin{proof}[Proof of Theorem~\ref{thm:nonflat}]
For each pair \(A\to B\) in the statement, regard \(a_i\) as an
element of \(A\) and \(b_i\) as an element of \(B\). Put
\(I=(a_1,a_2)\subset A\) and consider
\[
 \tau=a_1\otimes b_1+a_2\otimes b_2\in I\otimes_A B.
\]
By \eqref{eq:samples}, the multiplication map \(I\otimes_A B\to B\)
sends \(\tau\) to \(0\). Let \(K=\ker(A^2\xrightarrow{a} I)\) be
the syzygy module of \(a\). Right exactness of the ordinary tensor
product \cite[Tag~00DF]{StacksProject} gives an exact sequence
\(K\otimes_A B\to B^2\to I\otimes_A B\to0\) in which the column
\(b\) maps to \(\tau\). Suppose that \(\tau=0\). Then \(b\) is a
finite \(B\)-linear combination of elements of \(K\): each element
of \(K\otimes_A B\) is a finite sum of simple tensors, whether or
not \(K\) is finitely generated.

For the global map, the syzygies are defined on \(\R^2\) and their
coefficients on \(\R^2\times\R\). Setting \(y=y_j\) in the identity
for \(b\) would express every \(f_j\) through those same syzygies.

For the point-germ map, only finitely many representatives and
equations are involved. Choose one neighborhood \(V\) of the base
origin and \(\varepsilon>0\) so that the base syzygy equations hold
on \(V\) and the coefficient functions give the identity for \(b\)
on \(V\times(-\varepsilon,\varepsilon)\). Each fixed \(f_j\) has zero
germ at the origin. Here, however, \(V\) is fixed before sampling:
for every \(y_j<\varepsilon\), evaluating the identity of functions
at \(y=y_j\) expresses \(f_j\) on the same \(V\). Adjoining the
finitely many remaining \(f_j\), themselves syzygies, would give a
presentation of the whole family on \(V\).

For the map to \(S_{\R}\), a common restriction in the base gives
syzygies on \(V\) and the identity for \(b\) on \(V\times\R\).
The whole fiber is available, so sampling at every \(y_j\) would
present the full family on \(V\).

Each case contradicts the absence of a common finite list on any
base neighborhood of \(0\). In particular, the global case follows
directly from the global row and relation.

Thus \(\tau\ne0\) in each stated tensor product. Since \(A\)
is free over itself, the long exact Tor sequence for
\(0\to I\to A\to A/I\to0\) identifies the multiplication kernel
with \(\Tor_1^A(A/I,B)\)
\cite[Tags~00M0 and~00M3]{StacksProject}. The class corresponding
to \(\tau\) is therefore nonzero. Flatness would preserve the
injection \(I\hookrightarrow A\), a contradiction.
\end{proof}

The test module \(A/I\) has the finite presentation
\[
A^2\xrightarrow{(a_1,a_2)}A\longrightarrow A/I\longrightarrow0.
\]
This requires neither finite generation of the syzygy module \(K\)
nor finite presentation of the ideal \(I\) itself.

\section*{Acknowledgments}

The author used AI-assisted tools to explore proofs, check sources,
and edit the exposition. All mathematical statements and proofs are
the author's responsibility.

\printbibliography

@misc{Steffens2023,
  author = {Steffens, Pelle},
  title = {Derived {$C^\infty$}-Geometry {I}: Foundations},
  year = {2023},
  eprint = {2304.08671v2},
  archivePrefix = {arXiv}
}

@online{StacksProject,
  author = {{The Stacks project authors}},
  title = {The {Stacks} project},
  year = {2026},
  shorthand = {Stacks},
  url = {https://stacks.math.columbia.edu},
  urldate = {2026-12-01}
}

@unpublished{ZengNonflatness2026,
  author = {Zeng, Qingyun},
  title = {Nonflatness of smooth submersions in target dimension at least three},
  year = {2026},
  note = {Companion manuscript}
}

\end{document}